\documentclass[11pt,a4paper,reqno]{amsart}
\usepackage[margin=30mm]{geometry}
\usepackage{amssymb}
\usepackage{lmodern}
\usepackage[hidelinks]{hyperref}
\newtheorem{theorem}{Theorem}
\newtheorem{lemma}{Lemma}
\newtheorem{corollary}[theorem]{Corollary}
\DeclareMathOperator{\Aut}{Aut}

\title{The Minimum Order of an Overgroup Containing a Prescribed Root}
\author{ALEXEY GALT}
\date{}
\begin{document}
\begin{abstract}
We show that adjoining a square root of a single element of a finite
group $G$ can require an overgroup of order $2|G|^2$. This bound is
attained for every alternating group $A_n$ with $n\geq 251$. This
answers Question~1 of Baranov and Klyachko (2012) and establishes
the sharpness of the bound in Problem~18.46 of the Kourovka Notebook.

Moreover, for every fixed integer $n\geq 2$ and every alternating
group $G$ of sufficiently large degree, there is an element $g\in G$
such that the least order of an overgroup in which $g$ has an $n$th
root is $n|G|^n$. This gives affirmative answers to their Questions~2 and~3.
\end{abstract}
\maketitle
\pagestyle{plain}

\section{Introduction}

The solvability of equations over groups has been studied by many
authors. For an early survey of equations in groups, see
Lyndon~\cite{Lyndon}. A more recent account, with particular emphasis on equations over
solvable groups, is given by Roman'kov~\cite{Rom}.
Gerstenhaber and Rothaus~\cite{GR} used
topological methods to prove that nonsingular systems of equations
over finite groups have solutions in finite overgroups. 
Levin~\cite{Levin} gave an
explicit wreath product construction for solving positive equations
in one unknown over arbitrary groups. Brodskii~\cite{Brodskii}
studied equations over locally indicable groups, and
Klyachko~\cite{Klyachko} proved the solvability of unimodular
equations in one unknown over torsion-free groups. Fenn and
Rourke~\cite{FennRourke} developed Klyachko's method further.
A recent preprint by OpenAI~\cite{OpenAIKervaire} proposes a proof
that every unimodular equation in one unknown is solvable over an
arbitrary group, which would settle the Kervaire conjecture.

One may also ask how the overgroup containing a solution can be
chosen. Roman'kov~\cite{Rom} discusses this question in his survey
of equations over groups, with particular attention to solvable
groups. Klyachko, Mikheenko and Roman'kov~\cite{KMR} showed that
if the coefficient group has a subnormal series with torsion-free
abelian factors, then a nonsingular system can be solved in an
overgroup admitting such a series of the same length. For
unitriangular groups over a prime field, Menshov and
Roman'kov~\cite{MRroots} constructed explicit unitriangular
overgroups in which roots of a prescribed $p$-power degree can
be adjoined to all elements simultaneously. They also studied
the solvability of more general equations in unitriangular
overgroups~\cite{MReq}.

For finite groups,
a further natural question arises: how large must such an overgroup be?
Baranov and Klyachko \cite{BK} investigated this quantitative problem
for the simplest nontrivial equation, namely $x^2=g$.

For a finite group $G$ and an element $g\in G$, let $\mu(G,g)$ be the
least order of a finite group $H$ admitting an embedding $\iota:G\to H$
and an element $x\in H$ such that $x^2=\iota(g)$. We identify $G$ with
its image when the embedding is understood. 
The wreath product $G\wr \mathbb{Z}_2$ of $G$ and the cyclic group of order 2 gives $\mu(G,g)\le 2|G|^2$ for every pair $(G,g)$. In fact, this overgroup contains square roots of all elements of $G$ \cite{Levin}. Baranov and Klyachko proved that the quadratic order
of growth cannot be improved: if $p\equiv3\pmod4$ is prime and $g$ is
a reflection in the dihedral group $D_p$ of order $2p$, then
$\mu(D_p,g)\ge |D_p|^2$. They also showed that for dihedral groups
$\mu(D_p,g)\le |D_p|^2$, and asked whether the general upper bound is
attained for infinitely many groups.

\medskip
\noindent\textbf{Question 1} (Baranov and Klyachko \cite[\S3]{BK}).
Do there exist infinitely many finite groups $G$ such that, for some $g\in G$, each overgroup of $G$ in which $g$ is a square has order at least $2|G|^2$?

\medskip

In the 18th edition of the Kourovka Notebook, Klyachko posed the following question.

\medskip
\noindent\textbf{Problem~\cite[Problem~18.46]{Kourovka}.}
Every finite group $G$ embeds in a group $H$ of order at most
$2|G|^2$ in which every element of $G$ is a square. Is this bound sharp?

\medskip
An affirmative answer to Question~1 settles Problem~18.46: if adjoining
a square root of one element of $G$ already requires an overgroup of
order at least $2|G|^2$, then so does adjoining square roots of all
elements of $G$. Question~3 below, specialized to $n=2$, asks whether
this bound is attained for infinitely many pairwise nonisomorphic
finite groups.

Baranov and Klyachko also consider the adjunction of solutions to
positive equations of arbitrary degree. Recall that a positive equation
of degree $n$ over $G$ is an equation of the form
\[
 g_1xg_2x\cdots g_nx=1,\qquad g_i\in G.
\]
Levin's theorem \cite{Levin} asserts that the wreath product $G\wr\mathbb{Z}_n$, of order $n|G|^n$,
contains solutions to all positive equations of degree $n$ over $G$.
This leads to the following two questions of Baranov and Klyachko \cite[\S3]{BK}.

\medskip
\noindent\textbf{Question 2.}
Do there exist infinitely many finite groups $G$ such that each overgroup of $G$ containing solutions to all
positive equations of degree $n$ over $G$ has order at least $n|G|^n$?

\medskip
\noindent\textbf{Question 3.}
Do there exist infinitely many finite groups $G$ such that each overgroup $H$ of $G$ in which all elements
of $G$ are $n$th powers (of elements of $H$) has order at least $n|G|^n$?

\medskip
Roman'kov also records the square-root
question and versions of Questions~2 and~3 with a lower bound of the
form $f(n)|G|^n$ (see,~\cite[Question~9.2]{Rom}). 

In this paper we prove that for alternating groups of sufficiently large degree, a single prescribed
root can already force the full order of Levin's wreath product. 
As a corollary we get affirmative answers to all three questions.
We first state the square-root case, which answers Question~1. As observed in~\cite[Proposition~1]{BK}, 
the answer to this question must be found in groups close to simple.
 
\begin{theorem}\label{thm:main}
Let
$g=(1\,2)(3\,4\,5\,6)$ be a product of two cycles of lengths two and four of alternating group $A_m$ and $m\geq 251$. Then
\[
  \mu(A_m,g)=2|A_m|^2.
\]
\end{theorem}

It is easy to see that $g$ has no square root in $A_m$ for all $m\ge6$.
However, the conclusion of the theorem is not true for small $m$. For example,
\[
 A_6\cong\mathrm{PSL}_2(9)\hookrightarrow \mathrm{PGL}_2(9),
 \qquad |\mathrm{PGL}_2(9)|=2|A_6|.
\]
The group $\mathrm{PGL}_2(9)$ has a unique conjugacy class of elements of order $4$ 
and contains an element $x$ of order $8$. Therefore, $x^2$ is conjugate to $g$ and 
$\mu(A_6,g)=2|A_6|.$

The Mathieu group $M_{23}$ contains a subgroup isomorphic to $A_8$, has a unique conjugacy class of
elements of order $4$ and an element $x$ of order $8$ (\cite[p.71]{Atlas}). Thus, 
$$\mu(A_7,g)\leq |M_{23}|=10\,200\,960 < 12\,700\,800=2|A_7|^2, \quad \mu(A_8,g)\leq |M_{23}| < 2|A_8|^2.$$

Given an integer $n\ge2$, let $\mu_n(G,g)$ be the least order of a finite overgroup $H$ of $G$
in which $g$ has an $n$th root.

\begin{theorem}\label{thm:higher}
For each fixed $n\ge2$, put 
\[
 G=A_m,\qquad g=(1\,2)(3\,4\,\dots\,2n+2).
\]
Then $\mu_n(G,g)=n|G|^n$ for all sufficiently large $m$.
\end{theorem}

The lower bound for this one element gives the following two consequences
for the same family of alternating groups.

\begin{corollary}[Question 3]\label{cor:q3}
For each fixed $n\ge2$ and all sufficiently large $m$, the least order
of a finite overgroup $H$ in which every element of $G=A_m$ is an
$n$th power is $n|G|^n$.
\end{corollary}

The positive equations include $a^{-1}x^n=1$ for every $a\in G$,
so Corollary~\ref{cor:q3} implies

\begin{corollary}[Question 2]
For the same groups the least order of a finite overgroup containing
solutions to all positive equations of degree $n$ is also $n|G|^n$.
\end{corollary}

\section{Proof of Theorem~\ref{thm:main}}

\subsection*{Reduction to an almost simple group}
Let $G=A_m$. Choose an overgroup $H$ of order $\mu(G,g)$
and $x\in H$ with $x^2=g$. Minimality gives $H=\langle G,x\rangle$.
Suppose, towards a contradiction, that
\begin{equation}\label{eq:bound}
 |H|<2|G|^2.
\end{equation}
Let $K$ be a nontrivial normal subgroup of $H$. Then $K\cap G\trianglelefteq G$. 
If $K\cap G= 1$, then $G\simeq GK/K$ would embed in $H/K$ and $xK$ would
be a square root of $gK$, contrary to minimality.
Thus, every nontrivial normal subgroup $K$ of $H$ contains $G$.

Let $M$ be a minimal normal subgroup of $H$. It contains
$G$ and is therefore nonabelian. According to~\cite[Theorem~4.3A(iii)]{DM}, 
$M=T_1\times\cdots\times T_k$, where the $T_i$ are nonabelian simple groups which are conjugate in $H$.
Hence, the conjugation action by $H$ is transitive on the factors $T_i$. Each factor is normal in $M$, so
the action is induced by $H/M$. This quotient is generated by $xM$,
and $(xM)^2=gM=1$. Thus, $k\le2$.

If $k=2$, transitivity implies $|H:M|=2$. 
For $i=1,2$, let $\pi_i:T_1\times T_2\to T_i$ be the $i$th
coordinate projection and put $\varphi_i=\pi_i|_G$. 
Then there is some $i\in\{1,2\}$ with
$\ker\varphi_i\ne G$. For this $i$, simplicity of $G$ implies
$\ker\varphi_i=1$ and $G\cong\varphi_i(G)\le T_i.$
Thus, $|T_1|=|T_2|\ge |G|$, and hence
\[
|H|=2|T_1||T_2|\ge 2|G|^2,
\]
contradicting~\eqref{eq:bound}.

It follows that $M=T$ is simple. We have $C_H(T)\trianglelefteq H$. 
If $C_H(T)\neq1$, then $G\le C_H(T)$ and $G\le T$, contrary to
$C_H(T)\cap T=Z(T)=1$. Thus, the conjugation action gives an embedding of $H$ in $\Aut(T)$,
and, identifying $T$ with its inner automorphism group, we have
\[
 A_m=G\le T\le H\le\Aut(T).
\]

\subsection*{Simple overgroups of alternating groups}

The following lemma will be used in the proofs of Theorems~\ref{thm:main} and~\ref{thm:higher}.

\begin{lemma}\label{lem:simple}
Fix an integer $n\ge2$. For all sufficiently large $r$, if a finite
simple group $T$ contains a subgroup isomorphic to $A_r$ and
$|T|<n|A_r|^n$, then $T\cong A_d$ for some $d\ge r$. Moreover, for $n=2$ the conclusion holds for every $r\ge251$.
\end{lemma}
\begin{proof}
The group $T$ is nonabelian. By the classification of finite simple
groups, it suffices to exclude the sporadic groups and
the groups of Lie type. The sporadic groups have bounded order less than $|A_{251}|=251!/2$. 

According to~\cite[Proposition~5.3.7]{KL}, for $r\ge9$, every nontrivial projective
representation of $A_r$ in positive characteristic has dimension at least
$r-2$. 
The exceptional groups of Lie type admit faithful projective representations of dimension at most
$248$ in defining characteristic (see \cite[Table~5.4.C and Corollary~5.4.14]{KL}, or 
\cite[Table~1]{BM}). Restriction to $A_r$ excludes these families
for $r>250$. 

Suppose that $T$ is a classical group of Lie type, with natural module of dimension $s$
over a field of order $q$ and characteristic $p$. 
Restricting its faithful natural
projective representation to $A_r$ gives $s\ge r-2$. 

The order formulas for all classical groups (\cite[\S1.6.4]{BHR}) give the rough bound 
$$ |T|\ge q^{s(s-2)/4}\ge 2^{s(s-2)/4}.$$

For every fixed $n$ and all sufficiently large $r$, we have
$$ \log_2|T|\ge\frac{(r-2)(r-4)}4  >\log_2 n+nr\log_2 r\ge\log_2(n|A_r|^n).$$

This contradicts $|T|<n|A_r|^n$. If $n=2$, then for all $r\ge251$ the inequality above holds. 

Thus $T\cong A_d$ for some $d\ge r$.
\end{proof}

Applying Lemma~\ref{lem:simple} with $n=2$, we get 
\[
A_m=G\le T\cong A_d \text{ for some } d\ge m.
\]
Inequality \eqref{eq:bound} gives $d!<(m!)^2$, whereas
$(m!)^2<(2m)!$. Therefore $m\le d<2m$.

\subsection*{The cycle obstruction}
The idea of choosing the alternating groups is the following.
The square of a cycle of odd length is a cycle of the same length.
The square of a cycle of length $2k$ is the product of two disjoint cycles of length $k$. 
Thus in a square of a permutation the number of cycles of each prescribed even length is even.
The element $g$ has exactly one $2$-cycle and one $4$-cycle. 
Hence, it has no square root in $A_m$ or $S_m$, and what is important, 
adjoining fixed points preserves this obstruction.
It remains to show that, under the embedding into $\Aut(T)$, the group
$G=A_m$ has a unique nontrivial orbit and its action on this orbit
is equivalent to the natural action.


Let $\Gamma=\{1,\ldots,m\}$ be the natural set of points of $G=\operatorname{Alt}(\Gamma)$, 
and let $\Omega$ be the set of $d$ points on which $T\cong A_d$ acts naturally. 
Since $d\ge m$ is sufficiently large, $\Aut(A_d)=S_d$. 
The embedding
$H\hookrightarrow\Aut(T)$ therefore gives a faithful action
$\eta:H\hookrightarrow\operatorname{Sym}(\Omega)$. Denote
$\rho=\eta|_G$. We want to determine how $\rho(G)$ acts on $\Omega$.

There exists $\omega\in\Omega$ with nontrivial orbit $O=\omega^{\rho(G)}$.
Let $\rho(G)_\omega$ denote the stabilizer of $\omega$ in $\rho(G)$,
and put
\[
K=\rho^{-1}\bigl(\rho(G)_\omega\bigr)
=\{h\in G\,|\,\omega^{\rho(h)}=\omega\}.
\]
Since $|O|>1$, $K$ is a proper subgroup of $G$ and
$|\operatorname{Alt}(\Gamma):K|=|O|\le d<2m$.

We now apply~\cite[Theorem~5.2A]{DM} to $K\le G=\operatorname{Alt}(\Gamma)$ acting on $\Gamma$, with $r=2$. 
Since $m\ge251$, the only conclusion (i) of this theorem holds:

for some $\Delta\subseteq \Gamma$ with $|\Delta|<2$ we have 
\[
\{h\in G \,|\, j^h=j \text{ for every }j\in\Delta\}=G_{(\Delta)}
 \le K\le\ 
G_{\{\Delta\}}=\{h\in G \,|\, \Delta^h=\Delta\}.
\]

Since $K<G$, the set $\Delta$ is nonempty. As $|\Delta|<2$,
we have $\Delta=\{i\}$ for some $i\in\Gamma$. Both the pointwise
and the setwise stabilizer of $\{i\}$ are equal to $G_i$. 
Hence
$$\rho^{-1}\bigl(\rho(G)_\omega\bigr)=K=G_i.$$

According to~\cite[Lemma~1.6B]{DM}, the transitive $G$-actions on $O$ and on $\Gamma$ are
equivalent.
This argument can be applied to every nontrivial orbit, so each orbit has $m$ points. 
Since $d<2m$, the orbit $O$ is the only one of size $m$; all remaining points are fixed by $G$. 

Thus $\rho(g)$ has one
$2$-cycle and one $4$-cycle, with all other points fixed. The cycle
obstruction forbids a square root of $\rho(g)$ in
$\operatorname{Sym}(\Omega)$, but $x^2=g$ gives
$\eta(x)^2=\rho(g)$. 
\hfill$\square$

\section{Proof of Theorem~\ref{thm:higher}}

The idea of the proof is similar to the proof of Theorem~\ref{thm:main}.

Recall that Levin's theorem \cite{Levin} asserts that the wreath product $G\wr\mathbb{Z}_n$, of order $n|G|^n$, 
contains solutions to all positive equations of degree $n$ over $G$. 
In particular, this gives the upper bound $\mu_n(G,g)\le n|G|^n$.
Choose a finite overgroup $H$ of minimum order containing $x$ with
$x^n=g$. Suppose that $|H|<n|G|^n$. 

As in the proof of Theorem~\ref{thm:main}, $H=\langle G,x\rangle$
and every nontrivial normal subgroup of $H$ contains $G$.
Thus, a minimal nontrivial normal subgroup has the form
$M=T_1\times\ldots\times T_k$, where the $T_i$ are nonabelian simple groups which are conjugate in $H$.
The cyclic group $H/M=\langle xM\rangle$ has order dividing $n$,
and acts transitively on the factors $T_i$.
Hence, $x$ acts as a single $k$-cycle on the factors. The image of
$H/M$ in this action has order $k$, so $k\mid|H:M|\mid n$.

For $i=1,\ldots,k$, let $\pi_i:T_1\times\ldots\times T_k\to T_i$ be the $i$th
coordinate projection and put $\varphi_i=\pi_i|_G$. 
Since $\bigcap_{i=1}^k\ker\varphi_i=1$, we may choose $i$ such
that $\varphi_i$ is nontrivial. Put $T=T_i$. As $G$ is simple,
$\ker\varphi_i=1$, so $\varphi_i:G\to T$ is injective.

Put $q=n/k$. Since $k|T|^k\le |H|<n|G|^n$, we have
\begin{equation}\label{eq:factor-size}
|T|<q^{1/k}|G|^q .
\end{equation}

Since $\varphi_i$ embeds $A_m$ in $T$ and $|T|\le |H|<n|A_m|^n$,
Lemma~\ref{lem:simple} implies that $T\cong A_d$ for some $d\ge m$.
If $d\ge qm$, then
\[
|T|=\frac{d!}{2}
\ge \frac{(qm)!}{2}
\ge \frac{(m!)^q}{2}
=2^{q-1}|G|^q
\ge q^{1/k}|G|^q,
\]
contradicting \eqref{eq:factor-size}. Thus $m\le d<qm$ and, in
particular, $q\ge2$.

Conjugation by $x^k$ preserves $T$. Denote the induced automorphism
by $u$. Its $q$th power is conjugation by $x^{kq}=x^n=g$ on $T$.
For $t\in T$, the other coordinates of $g\in M$ centralize $t$, so
\[
u^q(t)=g^{-1}tg=\varphi_i(g)^{-1}t\varphi_i(g).
\]
Hence
\begin{equation}\label{eq:factor-root}
	u^q=\operatorname{Inn}(\varphi_i(g))\quad\text{in }\Aut(T),
\end{equation}
where $\operatorname{Inn}(a)$ denotes conjugation by $a$.

Let $\Gamma=\{1,\ldots,m\}$ be the natural set of points of
$G=\operatorname{Alt}(\Gamma)$, and let $\Omega$ be a set of $d$ points.
Choose an isomorphism $\iota:T\to\operatorname{Alt}(\Omega)$ and put
\[
\rho=\iota\circ\varphi_i:G\longrightarrow\operatorname{Sym}(\Omega).
\]
Since $d\ge m\ge7$, conjugation identifies
$\operatorname{Sym}(\Omega)$ with $\Aut(T)$ via $\iota$.
Under this identification $\operatorname{Inn}(\varphi_i(g))$
corresponds to $\rho(g)$. Hence \eqref{eq:factor-root} shows that
$\rho(g)$ is a $q$th power in $\operatorname{Sym}(\Omega)$.

Let $O=\omega^{\rho(G)}$ be any nontrivial orbit on $\Omega$, and put
\[
K=\rho^{-1}\bigl(\rho(G)_\omega\bigr)
=\{h\in G\mid\omega^{\rho(h)}=\omega\}.
\]
Then $K<G$ and $|G:K|=|O|\le d<qm\le nm$. Since $n$ is fixed,
we have $nm<\binom{m}{2}$ for all sufficiently large $m$.
Applying \cite[Theorem~5.2A]{DM} with $r=2$, as in the proof of
Theorem~\ref{thm:main}, we obtain $K=G_j$ for some $j\in\Gamma$.
Thus the transitive $G$-actions on $O$ and on $\Gamma$ are
equivalent \cite[Lemma~1.6B]{DM}. In particular, $|O|=m$,
and $\rho(g)$ has exactly one cycle of length $2n$ on $O$.

Let $t$ be the number of nontrivial orbits of $\rho(G)$ on $\Omega$.
Since $\rho$ is faithful, $t\ge1$. Since $tm\le d<qm$, we have $t<q$.
Thus $\rho(g)$ has exactly $t$ cycles of length $2n$ on $\Omega$.

On the other hand, since $q\mid n$, the number of cycles of length
$2n$ in a $q$th power is divisible by $q$. Indeed, raising a cycle
of length $b$ to the $q$th power gives $h=\gcd(b,q)$ cycles of
length $b/h$. If $b/h=2n$, then $b=2nh$ is divisible by $q$, so
$h=q$. Hence $q\mid t$, contradicting $1\le t<q$. 
\hfill$\square$

\end{document}